\documentclass[12pt]{article}

\usepackage{fullpage}

\usepackage[hidelinks,pdfusetitle]{hyperref}

\usepackage[normalem]{ulem}
\usepackage{mathrsfs,amsmath,amsthm,amsfonts,amssymb,amscd,cite}
\usepackage{graphicx}
\usepackage{epstopdf}
\usepackage{xcolor}
\usepackage{hyperref}
\usepackage{tikz}
\usepackage{comment}

\usepackage{authblk}

\allowdisplaybreaks[4]

\theoremstyle{definition}

\newtheorem {theorem}{Theorem}[section]
\newtheorem {lemma}[theorem]{Lemma}

\newtheorem {conjecture}[theorem]{Conjecture}

\newtheorem {claim}{Claim}[section]

\newtheorem{definition}[theorem]{Definition}

\title{Spanning trees with at most $k$ leaves in a $K_{1,p}$-free graph}

\author[1,2\thanks{ Email: weiyuanzhang@nuaa.edu.cn}]
{Weiyuan Zhang}

\author[1,2]{Shaohan Xu\thanks{Corresponding author. Email: xush0928@163.com.}}

\author[1,2\thanks{Email: kexxu1221@126.com}]
{Kexiang Xu}

\author[1,2\thanks{Email: wzhliu7502@nuaa.edu.cn}]
{Wenzhong Liu}

\affil[1]{\footnotesize School of Mathematics,
	Nanjing University of Aeronautics and Astronautics,
	Nanjing, Jiangsu, 210016, PR China}

\affil[2]
{\footnotesize
MIIT Key Laboratory of Mathematical Modelling and High Performance Computing of Air  Vehicles, Nanjing, Jiangsu, 210016, PR China
}

\date{}

\begin{document}
\maketitle

\begin{abstract}

For an integer $k\ge 2$, a $k$-ended tree is a tree with at most $k$ leaves.
Let $\sigma_k(G)$ be the minimum degree sum of an independent set of $k$ vertices in $G$. 
Ore's classical theorem gives a sufficient condition on $\sigma_2(G)$ for the existence of a Hamiltonian cycle.
Similarly, it is natural to seek a sufficient condition on $\sigma_k(G)$ for the existence of a spanning $k$-ended tree.
This problem is closely related to the Hamiltonian path problem, since a spanning $2$-ended tree is a Hamiltonian path.
Ozeki and Tsugaki conjectured that for each pair of integers $p\ge3$ and $k\ge2$, 
if $\sigma_{k+1}(G) \ge  n-\lfloor\frac{k}{p-2}\rfloor\left(1-\lfloor\frac{p-2}{k}\rfloor\right)$, 
then there is an integer $N_0(k,p)$ such that every connected $K_{1,p}$-free graph $G$ of order $n\ge N_0(k,p)$ has a spanning $k$-ended tree. 
In this paper, we prove this conjecture and give an explicit expression of $N_0(k,p)$.

\par\vspace{2mm}

\par\vspace{1mm}

\noindent{\bfseries  AMS Classification (2020): 05C05, 05C35}
\end{abstract}

\section{Introduction}

All graphs considered in this paper are finite and simple.
For a graph $G$, we denote its vertex set and edge set by $V(G)$ and $E(G)$, respectively.​
A set $I\subseteq V(G)$ is an \emph{independent set} in $G$ if no two distinct vertices of $I$ are adjacent in $G$. 
The independence number $\alpha(G)$ is the maximum cardinality of an independent set in $G$. 
For a graph $G$, the \emph{vertex connectivity} $\kappa(G)$ is the minimum cardinality of a set $X\subseteq V(G)$ such that $G[V(G)\setminus X]$ is disconnected or consists of a single vertex. 
For two graphs $G$ and $H$, we say that $G$ is \emph{$H$-free} if it contains no induced subgraph isomorphic to $H$.
For a positive integer $k$, define
$$
\sigma_k(G)=\min\left\{\sum_{v\in I}d_G(v)\;\colon\; I\subseteq V(G),\ I\text{ is independent},\ |I|=k\right\},
$$
where $\sigma_k(G)=\infty$ when $\alpha(G)<k$.

A Hamiltonian path (resp. Hamiltonian cycle) of a graph is a path (resp. cycle) which passes through all vertices of the graph.
A graph $G$ with at least two vertices is Hamiltonian-connected if for every pair of distinct vertices $u,v\in V(G)$, there is a Hamiltonian path in $G$ with endpoints $u$ and $v$.
For graphs of order $n\ge3$, Dirac \cite{Dirac1952} proved that
every graph with minimum degree at least $n/2$ has a Hamiltonian cycle.
Subsequently, Ore \cite{Ore1960} generalized this result to graphs with \(\sigma_2(G)\ge n\).
For more results on Hamiltonian paths and cycles, see, for example,
\cite{ChvatalErdos1972,Fan1984,LiEtAl2012,MS1985,OWestWu2011}.

A leaf of a tree is a vertex of degree one. 
For a graph of order at least two, a Hamiltonian path is a spanning tree with two leaves.
More generally, for an integer $k\ge2$, a tree with at most $k$ leaves is called a \textit{$k$-ended tree}.
Therefore, the existence of a spanning $k$-ended tree can be regarded as a generalization of Hamiltonian properties.​

For $k\ge2$, Las Vergnas \cite{LasVergnas1971} proved that a connected graph $G$ of order $n$ has a spanning $k$-ended tree if $\sigma_2(G)\ge n-k+1$ (see also Broersma and Tuinstra \cite{BroersmaTuinstra1998}).
Win \cite{Win1979} obtained the same conclusion under the assumption that $\alpha(G)\le\kappa(G)+k-1$.
Tsugaki and Yamashita \cite{TsugakiYamashita2007} gave a common generalization of these two results.
For $m\ge1$, they proved that an $m$-connected graph $G$ of order $n$ has a spanning $k$-ended tree if every independent set of $m+k$ vertices contains two distinct vertices $u$ and $v$ such that $d_G(u)+d_G(v)\ge n-k+1$.
For further results on spanning trees with few leaves, see
\cite{ChenEtAl2023,ChenChenHu2014,KanoEtAl2013,OzekiYamashita2011,Tsugaki2009,YanTsugaki2018}.

Several researchers have also studied the existence of spanning
$k$-ended trees in $K_{1,p}$-free graphs.
Kano \textit{et al.} \cite{KanoEtAl2012} and Salamon \cite{Salamon2010} independently proved that a connected $K_{1,3}$-free graph $G$ of order $n$ has a spanning $k$-ended tree if $\sigma_{k+1}(G)\ge n-k$.
Kyaw \cite{Kyaw2009,Kyaw2011} obtained analogous results for connected $K_{1,4}$-free graphs.
For connected $K_{1,5}$-free graphs $G$ of order $n$ satisfying $\sigma_{k+1}(G)\ge n-\lfloor k/3\rfloor$, the existence of a spanning $k$-ended tree was established for $k=4$ in  \cite{ChenHaHanh2019,WangCai2019}, $k=5$ in \cite{HuSun2020} and $k=6$ in \cite{SunLiu2019}.

After reviewing several of these results, Ozeki and Tsugaki \cite{OzekiTsugaki2023} proved that for all integers $k\ge2$ and $p\ge3$, a connected $K_{1,p}$-free graph $G$ of order $n$ has a spanning $k$-ended tree if $\sigma_{k+1}(G)\ge n+(k+1)(p-1)t$, where $t=\min\{p-2,k\}$.
They further proposed the following conjecture, which we state in an equivalent form.

\begin{conjecture}\cite{OzekiTsugaki2023}\label{OTcon}
Let $p\ge 3$ and $k\ge 2$ be integers.
There exists an integer $N_0(k,p)$ such that for a connected $K_{1,p}$-free graph $G$ of order $n\ge N_0(k,p)$
with  
$\sigma_{k+1}(G)\ge n-\lfloor\frac{k}{p-2}\rfloor\left(1-\lfloor\frac{p-2}{k}\rfloor\right)$ 
has a spanning $k$-ended tree.
\end{conjecture}

Conjecture~\ref{OTcon} holds for $p=3,4$ by the aforementioned
results.
Sun \textit{et al.} \cite{SunEtAl2025} confirmed the conjecture
for $p=5$ and all $k\ge2$.
Thus, only the cases $p\ge6$ remained open.

In this paper, we completely prove Conjecture~\ref{OTcon} and give an explicit expression of $N_0(k,p)$.


\begin{theorem}\label{thm:main}
Let $p\ge 3$ and $k\ge 2$ be integers.
Let $A=(k+1)(p-1)-1$ and $N_0(k,p)=\bigl[1+(k+1)(2A+1)\bigr]^{2k+1}$.
Every connected $K_{1,p}$-free graph $G$ of order $n\ge N_0(k,p)$ with 
$\sigma_{k+1}(G)\ge  n- \lfloor\frac{k}{p-2}\rfloor\left(1-\lfloor\frac{p-2}{k}\rfloor\right)$ 
has a spanning $k$-ended tree.
\end{theorem}

In Section 2, we prove several lemmas that will be needed. 
In Section 3, we give the proof of Theorem~\ref{thm:main}.

\section{Preliminaries}

In this section, we will prove several lemmas that are needed.
The following two lemmas are classical results in graph theory.

\begin{lemma}\cite{Win1979}
\label{lem:win}
Let $G$ be a connected graph and let $k\ge 2$ be an integer. If $\alpha(G)\le\kappa(G)+k-1$, then $G$ has a spanning $k$-ended tree.
\end{lemma}

\begin{lemma}\cite{ChvatalErdos1972}
\label{lem:chvatal-erdos}
Let $G$ be a graph with at least three vertices. 
If $\kappa(G)\ge\alpha(G)$, then $G$ has a Hamiltonian cycle. 
If $\kappa(G)>\alpha(G)$, then $G$ is Hamiltonian-connected.
\end{lemma}

By combining the above two lemmas, we proceed to establish two results required in what follows.
For $X\subseteq V(G)$, the induced subgraph on $X$ is denoted by $G[X]$. 
And we use $G-X$ to denote the graph obtained from $G$ by deleting all vertices in $X$ and their incident edges.
In particular, we denote by $G-v$  the graph obtained from $G$ by deleting $v\in V(G)$ and its incident edges. 
Let $L(T)$ denote the set of leaves of $T$.

\begin{lemma}\label{lem:root}
Let $G$ be a connected graph with $\alpha(G)\ge 2$, and let $R$ be a nonempty subset of $V(G)$.
For each $x\in R$, if every spanning tree of $G$ has at least $\alpha(G)$ leaves distinct from $x$, then both of the following hold:
\begin{enumerate}
\item[(i)] $V(G)$ can be partitioned into $\alpha(G)$ parts, each inducing a complete graph.
\item[(ii)] $G$ has a maximum independent set disjoint from $R$.
\end{enumerate}
\end{lemma}

\begin{proof}

We proceed by induction on $|V(G)|$. 
Since $G$ is connected and $\alpha(G)\ge 2$, we have $|V(G)|\ge 3$. 
If $|V(G)|=3$, then $G$ is a path, and the conclusion follows immediately.
Suppose that $|V(G)|\ge 4$ and that the lemma holds for all graphs
of smaller order satisfying its conditions.

We first show that $G$ has a cut vertex.
Suppose, to the contrary, that $G$ is $2$-connected.
If $\alpha(G)\ge 3$, then by Lemma~\ref{lem:win}, $G$ has a spanning tree with at most $\alpha(G)-1$ leaves, contrary to the condition on the number of leaves.
Hence $\alpha(G)=2$.
By Lemma~\ref{lem:chvatal-erdos}, $G$ has a Hamiltonian cycle $C$.
Let $x\in R$ and choose an edge $xy\in E(C)$.
Then $C-xy$ is a spanning $x$--$y$ path in $G$ and has exactly one leaf distinct from $x$, again contrary to the condition on the number of leaves. 

Hence $G$ has a cut vertex $v$.
Since $G$ is connected, each of the $m\ge2$ components $G_1,\dots,G_m$ of $G-v$ contains at least one neighbor of $v$.
For each $i$, we choose $u_i\in V(G_i)\cap N_G(v)$.

We construct a spanning tree $T_i$ of each $G_i$ as follows.
If $\alpha(G_i)\ge 2$, then by Lemma~\ref{lem:win} with $k=\alpha(G_i)$, we may choose $T_i$ with at most $\alpha(G_i)$ leaves.
If $\alpha(G_i)=1$, then $G_i$ is complete and we take $T_i$ to be a spanning path of $G_i$ starting at $u_i$, allowing the trivial path when $|V(G_i)|=1$.

Let $T$ be the spanning tree of $G$ obtained from the union of $T_1,\ldots,T_m$ by adding $v$ and the edges $vu_1,\ldots,vu_m$.

\begin{claim}\label{upper-leaf-Gi}
We have
\begin{equation}\label{eq:root-components}
|L(T)|=\sum_{i=1}^{m}\alpha(G_i)=\alpha(G).
\end{equation}
Moreover, $|L(T)\cap V(G_i)|=\alpha(G_i)$ for each $1\le i\le m$
and $L(T)\cap R=\varnothing$.
\end{claim}

\noindent\textit{Proof of Claim~\ref{upper-leaf-Gi}.}
Since $d_T(v)=m\ge 2$, we have $v\notin L(T)$.

If $\alpha(G_i)\ge 2$, adding the edge $vu_i$ creates no new leaf in $V(G_i)$. 
Since $T_i$ has at most $\alpha(G_i)$ leaves, $V(G_i)$ contains at most $\alpha(G_i)$ leaves of $T$.
If $\alpha(G_i)=1$ and $|V(G_i)|\ge 2$, only the endpoint
of $T_i$ distinct from $u_i$ remains a leaf of $T$.
If $|V(G_i)|=1$, then $u_i$ itself is a leaf of $T$.
Consequently,
$|L(T)\cap V(G_i)|\le\alpha(G_i)$, for each $1\le i\le m.$

Since $R\ne\varnothing$, the condition on the number of leaves implies that
$|L(T)|\ge\alpha(G)$.
On the other hand, the union of maximum independent sets
of $G_1,\ldots,G_m$ is an independent set of $G$.
It follows that
$$
\alpha(G) \le |L(T)| =\sum_{i=1}^{m}|L(T)\cap V(G_i)|
\le\sum_{i=1}^{m}\alpha(G_i) \le\alpha(G).
$$
Hence equality holds throughout.
In particular, \eqref{eq:root-components} holds and $|L(T)\cap V(G_i)|=\alpha(G_i)$ for each $i$.

If $x\in L(T)\cap R$, then $T$ has exactly $\alpha(G)-1$ leaves distinct from $x$. 
This contradicts the condition that every spanning tree of $G$ has at least $\alpha(G)$ leaves distinct from $x$.
Thus $L(T)\cap R=\varnothing$.
$\blacksquare$

\medskip

We next show that the induction hypothesis can be applied
to each noncomplete component of $G-v$.
For each $i$ with $\alpha(G_i)\ge 2$, let
$$
R_i=(R\cup N_G(v))\cap V(G_i).
$$
Note that $R_i\ne\varnothing$ since $u_i\in R_i$.

\begin{claim}\label{claim:root-induction}
For each $i$ with $\alpha(G_i)\ge 2$ and each $x\in R_i$,
every spanning tree of $G_i$ has at least $\alpha(G_i)$
leaves distinct from $x$.
\end{claim}

\noindent\textit{Proof of Claim~\ref{claim:root-induction}.}
Fix an index $i$ with $\alpha(G_i)\ge 2$ and a vertex $x\in R_i$.
Let $T_i^*$ be an arbitrary spanning tree of $G_i$.

We construct a spanning tree $T^*$ of $G$ by replacing $T_i$
with $T_i^*$.
For each $j\ne i$, we keep $T_j$ and the edge $vu_j$ unchanged.
The edge joining $v$ to $T_i^*$ is chosen according to
the following two cases.

\medskip
\noindent\textbf{Case 1.} $x\notin N_G(v)$.

By the definition of $R_i$, we have $x\in R$.
We join $v$ to $T_i^*$ by the edge $vu_i$.
Every spanning tree of $G$ has at least $\alpha(G)$ leaves distinct from $x$. 
Therefore, $T^*$ has at least $\alpha(G)$ leaves distinct from $x$.

\medskip
\noindent\textbf{Case 2.} $x\in N_G(v)$.

We join $v$ to $T_i^*$ by the edge $vx$.
Since
$d_{T^*}(x)=d_{T_i^*}(x)+1\ge 2,$
$x$ is not a leaf of $T^*$.
Since $R\ne\varnothing$, the condition on the number of leaves implies that $T^*$ has at least $\alpha(G)$ leaves, all distinct from $x$.

\medskip

In either case, $T^*$ has at least $\alpha(G)$ leaves distinct from $x$.
Moreover, $d_{T^*}(v)=m\ge 2$ and every vertex outside $V(G_i)$ has the same degree in $T^*$ as in $T$.
Thus, by Claim~\ref{upper-leaf-Gi} and \eqref{eq:root-components}, the number of leaves of $T^*$ outside $V(G_i)$ is exactly
$ \sum_{j\ne i}\alpha(G_j)=\alpha(G)-\alpha(G_i). $

Consequently, at least $\alpha(G_i)$ leaves of $T^*$ in $V(G_i)$ are distinct from $x$.
Since adding an edge from $v$ to $T_i^*$ creates no new leaf in $V(G_i)$, all these vertices are leaves of $T_i^*$.
This proves the claim.
$\blacksquare$

\medskip

For each $i$ with $\alpha(G_i)\ge 2$, it follows from Claim~\ref{claim:root-induction} that $G_i$ and $R_i$ satisfy the conditions of the lemma.
Since $|V(G_i)|<|V(G)|$, the induction hypothesis yields a partition of $V(G_i)$ into $\alpha(G_i)$ parts, each inducing a complete graph, and an independent set $I_i$ of size $\alpha(G_i)$ in $V(G_i)\setminus R_i.$

For each $i$ with $\alpha(G_i)=1$, we take $V(G_i)$
itself as the only part of its partition.
By Claim~\ref{upper-leaf-Gi}, $V(G_i)$ contains exactly
one leaf $x_i$ of $T$ and $x_i\notin R$.
Let $I_i=\{x_i\}$.

Since no edge of $G$ joins two distinct components of $G-v$, the set
$I=\bigcup_{i=1}^{m}I_i$
is independent in $G-R$.
By \eqref{eq:root-components}, we have
$$
|I|=\sum_{i=1}^{m}|I_i|
=\sum_{i=1}^{m}\alpha(G_i)=\alpha(G).
$$
This proves (ii) of Lemma \ref{lem:root}.

Combining the partitions of $V(G_1),\ldots,V(G_m)$, we obtain a partition of $V(G)\setminus\{v\}$ into $\alpha(G)$ parts.
For each part $X$ of this partition, $G[X]$ is a complete graph.
It remains to show that $v$ can be added to one of these parts.

\begin{claim}\label{claim:root-complete}
There exists an index $i$ such that $\alpha(G_i)=1$
and $V(G_i)\subseteq N_G(v)$.
\end{claim}

\noindent\textit{Proof of Claim~\ref{claim:root-complete}.}
Suppose, to the contrary, that
$V(G_i)\nsubseteq N_G(v)$ for every $i$ with $\alpha(G_i)=1$.
For each such $i$, choose a vertex
$y_i\in V(G_i)\setminus N_G(v)$.
Recall that $I_j\cap N_G(v)=\varnothing$ for each $j$
with $\alpha(G_j)\ge 2$.
Thus the set
$$
\{v\}\cup\{y_i:\alpha(G_i)=1\}
\cup\bigcup_{j:\,\alpha(G_j)\ge 2}I_j
$$
is independent in $G$.
By \eqref{eq:root-components}, its cardinality is
$$
1+\sum_{i=1}^{m}\alpha(G_i)=\alpha(G)+1,
$$
contrary to the definition of $\alpha(G)$.
$\blacksquare$

\medskip

Choose an index $i$ as in Claim~\ref{claim:root-complete}.
Since $G_i$ is complete and $V(G_i)\subseteq N_G(v)$,
the graph $G[V(G_i)\cup\{v\}]$ is complete.
Replacing the part $V(G_i)$ by $V(G_i)\cup\{v\}$ gives the required partition of $V(G)$ into $\alpha(G)$ parts, each inducing a complete graph.
This proves (i) of Lemma \ref{lem:root}.
\end{proof}


We use $\sqcup$ to denote disjoint union of sets.
Let $\mathcal{P}$ be a partition of $V(G)$ into $r$ nonempty parts.
The \emph{quotient graph} $Q$ of $\mathcal{P}$ is the simple graph
with vertex set $\mathcal{P}$ in which two distinct parts are adjacent
if and only if an edge of $G$ joins them.

\begin{definition}\label{defadd}
We call $\mathcal{P}$ an \emph{admissible $r$-partition} of $G$
if the following conditions hold for every $X\in\mathcal{P}$:
\begin{enumerate}
\item[(a)] If $|X|\ge 2$, then $G[X]$ is Hamiltonian-connected.
\item[(b)] If $d_Q(X)\ge 2$, then $|X|\ge 2$ and exactly one vertex
of $X$ has a neighbor outside $X$.
\end{enumerate}
\end{definition}

\begin{samepage}
\begin{lemma}\label{lem:quotient}
Let $k\ge 2$ and $q\ge 1$ be integers.
Let $G$ be a connected graph with
$V(G)=D_1\sqcup\cdots\sqcup D_q\sqcup W$,
where $G[D_i]$ is Hamiltonian-connected for $1\le i\le q$.
If $q+\alpha(G[W])\le k+1$, then at least one of the following holds:
\begin{enumerate}
\item[(i)] $G$ has a spanning $k$-ended tree.
\item[(ii)] $G$ has an admissible $(k+1)$-partition.
\end{enumerate}
\end{lemma}
\end{samepage}

\begin{proof}
Let $W_1,\ldots,W_m$ be the vertex sets of the components of $G[W]$,
where $m=0$ if $W=\varnothing$. Consider the partition
$$
\mathcal{P}_0=\{D_1,\ldots,D_q,W_1,\ldots,W_m\}
$$
of $V(G)$, and let $Q_0$ be its quotient graph.
If $q+m=1$, then $D_1=V(G)$ and $G$ is Hamiltonian-connected.
Since $k\ge 2$, any Hamiltonian path of $G$ is a spanning $k$-ended tree. Thus (i) holds. 
Henceforth, assume that $q+m\ge 2$.

We construct a spanning tree $T$ of $G$ with at most
$q+\alpha(G[W])$ leaves as follows.
For each noncomplete component $G[W_j]$ of $G[W]$, we have
$\alpha(G[W_j])\ge 2$ and $\kappa(G[W_j])\ge 1$.
Thus Lemma~\ref{lem:win} with $k=\alpha(G[W_j])$ yields
a spanning tree of $G[W_j]$ with at most $\alpha(G[W_j])$ leaves.

Since $G$ is connected, so is $Q_0$.
For each edge of an arbitrary spanning tree of $Q_0$, we choose
one edge of $G$ joining the corresponding parts.
In each $G[D_i]$ and each complete component of $G[W]$, we take
a spanning path starting at an endpoint of one of the chosen edges,
allowing trivial paths.
The chosen edges join these paths and trees into a spanning tree $T$ of $G$.
Since each such path contributes at most one leaf to $T$, we have
\begin{equation}\label{eq:quotient-leaves}
|\{u\in V(G):d_T(u)=1\}|
\le q+\sum_{j=1}^m\alpha(G[W_j])
=q+\alpha(G[W])\le k+1.
\end{equation}

If $q+\alpha(G[W])\le k$, then $T$ is a spanning $k$-ended tree of $G$, and hence (i) holds.

It remains to consider the case $q+\alpha(G[W])=k+1$.
We may now assume that (i) fails, so every spanning tree of $G$ has at least $k+1$ leaves. To prove (ii), we first refine $\mathcal{P}_0$ so that every nonsingleton part induces a Hamiltonian-connected subgraph of $G$.

\begin{claim}\label{claim:quotient-refinement}
For each $1\le j\le m$, $W_j$ can be partitioned into
$\alpha(G[W_j])$ parts, each inducing a complete graph.
\end{claim}

\noindent\textit{Proof of Claim~\ref{claim:quotient-refinement}.}
Fix $j$. If $\alpha(G[W_j])=1$, then $G[W_j]$ is complete
and the partition $\{W_j\}$ suffices.
Suppose that $\alpha(G[W_j])\ge 2$ and let
$$
R_j=\{x\in W_j:N_G(x)\setminus W\ne\varnothing\}.
$$
Since $q\ge 1$, we have $W\subsetneq V(G)$.
No edge of $G$ joins $W_j$ to $W\setminus W_j$.
Thus the connectedness of $G$ implies that $R_j\ne\varnothing$.

To apply Lemma~\ref{lem:root}, fix an arbitrary vertex $x\in R_j$
and an arbitrary spanning tree $T_j$ of $G[W_j]$.
Choose an edge $xy\in E(G)$ with $y\in D_i$ for some $i$.
Since $Q_0$ is connected, we may choose a spanning tree of $Q_0$
containing $W_jD_i$.
We repeat the construction of $T$ using this spanning tree,
with $xy$ representing $W_jD_i$ and $T_j$ as the spanning tree
of $G[W_j]$. Let $T^*$ be the resulting spanning tree of $G$.

By the same estimates as in \eqref{eq:quotient-leaves},
the number of leaves of $T^*$ outside $W_j$ is at most
$$
q+\sum_{t\ne j}\alpha(G[W_t])
=q+\alpha(G[W])-\alpha(G[W_j])
=k+1-\alpha(G[W_j]).
$$
Since $T^*$ has at least $k+1$ leaves, at least $\alpha(G[W_j])$
lie in $W_j$. All are leaves of $T_j$ distinct from $x$, since $T_j$
is nontrivial and $d_{T^*}(x)\ge d_{T_j}(x)+1\ge 2$.
Since $x$ and $T_j$ were arbitrary, Lemma~\ref{lem:root} applied to
$G[W_j]$ and $R_j$ gives the desired partition.
$\blacksquare$

\medskip

Let $\mathcal{P}$ be obtained from $\mathcal{P}_0$ by retaining
$D_1,\ldots,D_q$ and replacing each $W_j$ by the parts given by
Claim~\ref{claim:quotient-refinement}.
Since $q+\alpha(G[W])=k+1$, we have
$$
|\mathcal{P}|=q+\sum_{j=1}^m\alpha(G[W_j])
=q+\alpha(G[W])=k+1.
$$
Every nonsingleton part either is some $D_i$ or induces a complete graph.
Thus $\mathcal{P}$ satisfies condition (a) in the definition of
an admissible partition.
Let $Q$ be the quotient graph of $\mathcal{P}$.

\begin{claim}\label{claim:quotient-attachment}
For every $X\in\mathcal{P}$ with $d_Q(X)\ge 2$, we have $|X|\ge 2$
and exactly one vertex of $X$ has a neighbor outside $X$.
\end{claim}

\noindent\textit{Proof of Claim~\ref{claim:quotient-attachment}.}
Fix such a part $X$ and choose two distinct neighbors $Y,Z$ of $X$ in $Q$.
Let $xy$ and $x'z$ be arbitrary edges of $G$ with
$x,x'\in X$, $y\in Y$ and $z\in Z$.
Since $XY$ and $XZ$ form a path in the connected graph $Q$,
they extend to a spanning tree of $Q$.

We use $xy$ and $x'z$ to represent $XY$ and $XZ$, respectively,
and choose the remaining edges between parts as before.
By condition (a), in each of the other $k$ parts we may take a spanning
path starting at an endpoint of a chosen edge, allowing trivial paths.
Together with any spanning tree of $G[X]$, these paths and the chosen
edges form a spanning tree $T'$ of $G$ with at most one leaf in each
part other than $X$.

\noindent\textbf{Case 1.} $|X|=1$.

Then $X=\{x\}$ and $xy,xz\in E(T')$, so $d_{T'}(x)\ge 2$.
Since $x$ is not a leaf in the resulting spanning tree of $G$, 
the contribution of the part $X$ to the number of leaves of the spanning tree is zero.
Hence $T'$ has at most $k$ leaves, contrary to our assumption that (i) fails.

\noindent\textbf{Case 2.} $|X|\ge 2$.

If $x\ne x'$, we take a Hamiltonian $x$--$x'$ path in $G[X]$ by (a).
The edges $xy$ and $x'z$ make both endpoints internal vertices of $T'$.
Thus $T'$ again has at most $k$ leaves, a contradiction. Hence $x=x'$.

Since our choices were arbitrary, any two edges leaving $X$ for distinct
parts have the same endpoint in $X$. Comparing each edge leaving $X$
with $xz$ if it joins $X$ to $Y$, and with $xy$ otherwise, shows that
this endpoint is always $x$.
$\blacksquare$

By Claim~\ref{claim:quotient-attachment}, $\mathcal{P}$ also satisfies
condition (b). Hence $\mathcal{P}$ is an admissible $(k+1)$-partition
of $G$, proving (ii).
\end{proof}

\section{Proof of the main result}

\begin{proof}[Proof of Theorem~\ref{thm:main}]
Recall that $A=(k+1)(p-1)-1$ and write $B=1+(k+1)(2A+1)$, so that $N_0(k,p)=B^{2k+1}$.
Let $G$ be a connected $K_{1,p}$-free graph of order $n\ge N_0(k,p)$.
For brevity, let 
$$d:=\left\lfloor \frac{k}{p-2}\right\rfloor\left(1-\left\lfloor\frac{p-2}{k}\right\rfloor\right).$$
That is, $d=0$ if $k\le p-2$ and $d=\lfloor k/(p-2)\rfloor$ if $k\ge p-1$.
Then we have
\begin{equation}\label{eq:sigma-assumption}
\sigma_{k+1}(G)\ge n-d.
\end{equation}

Suppose, to the contrary, that $G$ has no spanning $k$-ended tree.
We shall use Lemma~\ref{lem:quotient} to obtain an admissible $(k+1)$-partition of $G$.

\begin{claim}\label{claim:main-independence}
We have $\kappa(G)+k\le\alpha(G)\le A$.
\end{claim}

\noindent\textit{Proof of Claim~\ref{claim:main-independence}.}
Since $G$ has no spanning $k$-ended tree,
by Lemma~\ref{lem:win}, $\alpha(G)\ge\kappa(G)+k\ge k+1$.
Let $I$ be a maximum independent set of $G$.
By \eqref{eq:sigma-assumption}, each $(k+1)$-element subset of $I$ has degree sum at least $n-d$.

There are $\binom{\alpha(G)}{k+1}$ such subsets. 
A $(k+1)$-element subset containing $v\in I$ consists of $v$ and $k$ vertices from $I\setminus\{v\}$. Thus $v$ belongs to exactly $\binom{\alpha(G)-1}{k}$ of the subsets.
Summing over these subsets gives 
\begin{equation}\label{eq:independent-subsets}
\begin{aligned}
\binom{\alpha(G)}{k+1}(n-d)
&\le \sum_{\substack{J\subseteq I\\ |J|=k+1}}\sum_{v\in J}d_G(v)
 =\sum_{v\in I}\sum_{\substack{J\subseteq I\\ |J|=k+1\\ v\in J}}d_G(v)\\
&=\binom{\alpha(G)-1}{k}\sum_{v\in I}d_G(v).
\end{aligned}
\end{equation}
That is, 
\begin{equation}\label{low}
\frac{\alpha(G)}{k+1}(n-d)\le \sum_{v\in I}d_G(v).
\end{equation}

Since $I$ is independent and $G$ is $K_{1,p}$-free, each vertex outside $I$ has at most $p-1$ neighbors in $I$.
We count the edges between $I$ and $V(G)\setminus I$ in two ways:
\begin{equation}\label{upp}
\sum_{v\in I}d_G(v)=\sum_{u\in V(G)\setminus I}|N_G(u)\cap I|\le (p-1)(n-\alpha(G)).
\end{equation}
Combining \eqref{low} and \eqref{upp}, we have
\begin{equation}\label{eq:alpha-product}
\alpha(G)\bigl[n+(k+1)(p-1)-d\bigr]\le (k+1)(p-1)n.
\end{equation}
\begin{samepage}
Since $d\le k<(k+1)(p-1)$, \eqref{eq:alpha-product} gives $\alpha(G)<(k+1)(p-1)$.
Therefore, we have
\begin{equation}\label{eq:alpha-bound}
\alpha(G)\le (k+1)(p-1)-1=A.
\end{equation}
In particular, $\kappa(G)\le A-k$.
\hfill$\blacksquare$
\end{samepage}

\medskip

For each nonnegative integer $s$, let
\begin{equation}\label{eq:threshold}
F(s)=(k+1)(2A+1)(s+1).
\end{equation}
Our aim is to find a proper subset $S$ of $V(G)$ such that every component $C$ of $G[V(G)\setminus S]$ satisfies $|V(C)|>F(|S|)$ and $\kappa(C)\ge F(|S|)$.
To this end, we construct $S$ by the following procedure.

\par\smallskip\noindent
\begin{minipage}{\linewidth}
\hrule
\begin{tabbing}
\hspace*{1.5em}\=\hspace*{1.5em}\=\kill
\textbf{initialize} $S=\varnothing$\\
\textbf{loop}\\
\> Find the connected components of $G[V(G)\setminus S]$.\\
\> \textbf{if} some component $C$ satisfies $|V(C)|\le F(|S|)$ \textbf{then}\\
\>\> (i) Choose such a $C$ and set $S\gets S\cup V(C)$.\\
\> \textbf{else if} some component $C$ satisfies $\kappa(C)<F(|S|)$ \textbf{then}\\
\>\> (ii) Choose such a $C$ and a minimum vertex cut $Z$ of $C$.\\
\>\> Set $S\gets S\cup Z$.\\
\> \textbf{else}\\
\>\> \textbf{return} $S$.\\
\textbf{end loop}
\end{tabbing}
\par\hrule
\end{minipage}
\par\smallskip

We first verify that the procedure is well defined.
Since (i) takes precedence over (ii), every component $C$ chosen in (ii) satisfies $1\le\kappa(C)<F(|S|)<|V(C)|$.
Since $F(|S|)$ is an integer, $\kappa(C)\le |V(C)|-2$ and hence $C$ is not complete.
Thus $C$ has a nonempty minimum vertex cut $Z$, and deleting $Z$ splits $C$ into at least two nonempty components.
Since both operations strictly increase $|S|$ and $|S|\le n$, the procedure terminates.

Let $C_1,\ldots,C_q$ be the components of $G[V(G)\setminus S]$ at termination.
Since neither (i) nor (ii) is applicable, each $C_i$ satisfies the following inequalities:
\begin{equation}\label{eq:remaining-components}
|V(C_i)|>F(|S|),\qquad \kappa(C_i)\ge F(|S|).
\end{equation}
From the stopping rule alone, we cannot exclude the possibility that $S=V(G)$.
To rule this out, we bound the growth of $S$ and the number of operations.

Let $S_j$ denote the set $S$ after $j$ operations, so that $S_0=\varnothing$.
If the $(j+1)$-th operation is applied to a component $C$ of $G[V(G)\setminus S_j]$, it adds either all of $V(C)$ or a minimum vertex cut of $C$ to $S_j$.
In either case, we know that at most $F(|S_j|)$ vertices are added.
For each integer $j\ge 0$, let 
$$M_j:=[1+(k+1)(2A+1)]^j-1.$$
By \eqref{eq:threshold}, the sequence $(M_j)_{j\ge 0}$ satisfies the following recurrence:
\begin{equation}\label{eq:order-recurrence}
M_0=0,\qquad M_j+F(M_j)=[1+(k+1)(2A+1)](M_j+1)-1=M_{j+1}.
\end{equation}
We show by induction that $|S_j|\le M_j$ whenever $S_j$ is defined.
For $j=0$, we have $|S_0|=M_0=0$.
Suppose that the procedure performs at least $j+1$ operations and that $|S_j|\le M_j$.
The monotonicity of $F$ and \eqref{eq:order-recurrence} give the induction step:
\begin{equation}\label{eq:removed-step}
|S_{j+1}|\le |S_j|+F(|S_j|)\le M_j+F(M_j)=M_{j+1}.
\end{equation}

\begin{claim}\label{claim:main-operations}
The procedure performs at most $2k$ operations and returns a proper subset $S$ of $V(G)$.
\end{claim}

\noindent\textit{Proof of Claim~\ref{claim:main-operations}.}
Suppose that the procedure performs at least $2k+1$ operations.
Initially, $S_0=\varnothing$ and $G$ is connected.
Since $n>F(0)$, operation (i) is not applicable.
On the other hand, by Claim~\ref{claim:main-independence}, we have $\kappa(G)\le A-k<F(0)$.
Thus the first operation is (ii), and $S_1$ is a minimum vertex cut of $G$.
Consequently, $|S_1|=\kappa(G)\le A-k$.
Recall that $B=1+(k+1)(2A+1)$. 
For $1\le j\le 2k$, we use \eqref{eq:removed-step} and \eqref{eq:threshold} to bound $|S_{j+1}|+1$ in terms of $|S_j|+1$:
$$
\begin{aligned}
|S_{j+1}|+1
&\le |S_j|+F(|S_j|)+1\\
&=\bigl[1+(k+1)(2A+1)\bigr](|S_j|+1)\\
&=B(|S_j|+1).
\end{aligned}
$$
Using $|S_1|\le A-k$, we have 
\begin{equation}\label{upp-S2k+1}
\begin{aligned}
|S_{2k+1}|+1
&\le B(|S_{2k}|+1)\\
&\le B^2(|S_{2k-1}|+1)\\
&\ \ \vdots\\
&\le B^{2k}(|S_1|+1)\\
&\le (A-k+1)B^{2k}.
\end{aligned}
\end{equation}

To derive a contradiction, we show that $(2k+1)|S_{2k+1}|\ge n+2$ by applying \eqref{eq:sigma-assumption} to a suitably chosen independent set of $k+1$ vertices.
Let $h$ be the number of applications of (i) among the first $2k+1$ operations.
Let $Y_1,\ldots,Y_h$ be the vertex sets of the components removed by (i) during these operations, in the order in which they are removed.
If $Y_i$ is added to $S$ at the $j$-th operation, then $G[Y_i]$ is a component of $G[V(G)\setminus S_{j-1}]$ and $S_j=S_{j-1}\sqcup Y_i$.
Thus $Y_1,\ldots,Y_h$ are pairwise disjoint subsets of $S_{2k+1}$.
The vertices in $S_{2k+1}\setminus\bigcup_{i=1}^h Y_i$ are precisely those added by (ii).

Since $|S_{2k+1}|\le M_{2k+1}=N_0(k,p)-1<n$, the graph $G[V(G)\setminus S_{2k+1}]$ is nonempty.
Let $Y'_1,\ldots,Y'_\ell$ be the vertex sets of its components, indexed so that $|Y'_1|\le\cdots\le |Y'_\ell|$.
In particular, $\ell\ge 1$ and $\sum_{i=1}^{\ell}|Y'_i|=n-|S_{2k+1}|$.
Since $G[Y_i]$ is a connected component of $G[V(G)\setminus S_{j-1}]$,  no edge of $G$ joins $Y_i$ to $Y_t$ for $i<t\le h$ or to $Y'_t$ for $1\le t\le\ell$.
Therefore, no edge of $G$ joins two distinct sets among $Y_1,\ldots,Y_h,Y'_1,\ldots,Y'_\ell$.

We construct the independent set $I$ of size $k+1$ in $G$ according to the following two cases.

\noindent\textbf{Case 1.} $h\ge k+1$.

We choose one vertex from each of $Y_1,\ldots,Y_{k+1}$ to form $I$.
In this case, $I\subseteq S_{2k+1}$.

\noindent\textbf{Case 2.} $h\le k$.

Among the first $2k+1$ operations, we apply Operation (i) $h$ times and Operation (ii) $2k+1-h$ times.
Each application of (i) decreases the number of components of the remaining graph (i.e., $G-S$) by one, whereas each application of (ii) increases this number by at least one.
Since $G$ is connected, we obtain
$$
\ell\ge 1+(2k+1-h)-h=2(k+1-h).
$$
We choose one vertex from each of $Y_1,\ldots,Y_h$ and one vertex from each of $Y'_1,\ldots,Y'_{k+1-h}$ to form $I$.
By the ordering of the remaining components, we have $|Y'_i|\le |Y'_{i+k+1-h}|$ for $1\le i\le k+1-h$.
Therefore, we obtain
$$
2\sum_{i=1}^{k+1-h}|Y'_i|\le \sum_{i=1}^{2(k+1-h)}|Y'_i|\le \sum_{i=1}^{\ell}|Y'_i|=n-|S_{2k+1}|.
$$

\medskip

In either case, $I$ is an independent set of size $k+1$ in $G$.
Each $x\in I\cap S_{2k+1}$ belongs to some $Y_i$ and has no neighbor outside $S_{2k+1}$, so $d_G(x)\le |S_{2k+1}|-1$.
For each $x\in I\cap Y'_i$, we have $N_G(x)\subseteq S_{2k+1}\cup Y'_i$ and hence $d_G(x)\le |S_{2k+1}|+|Y'_i|-1$.

By the construction of $I$, we have $|I\cap Y'_i|\le 1$ for each $1\le i\le\ell$.
Applying \eqref{eq:sigma-assumption} to $I$, we obtain
$$
\begin{aligned}
n-d
&\le \sigma_{k+1}(G)\le\sum_{x\in I}d_G(x)\\
&=\sum_{x\in I\cap S_{2k+1}}d_G(x)
+\sum_{i=1}^{\ell}\sum_{x\in I\cap Y'_i}d_G(x)\\
&\le |I\cap S_{2k+1}|(|S_{2k+1}|-1)
+\sum_{i=1}^{\ell}|I\cap Y'_i|(|S_{2k+1}|-1+|Y'_i|)\\
&=|I|(|S_{2k+1}|-1)
+\sum_{i=1}^{\ell}|I\cap Y'_i|\cdot|Y'_i|\\
&=(k+1)(|S_{2k+1}|-1)
+\sum_{\substack{1\le i\le\ell\\ I\cap Y'_i\ne\varnothing}}|Y'_i|\\
&\le (k+1)(|S_{2k+1}|-1)+\frac{n-|S_{2k+1}|}{2}.
\end{aligned}
$$
Using $d\le k$, we have
\begin{equation}\label{S2k+1low}
(2k+1)|S_{2k+1}|\ge n+2(k+1-d)\ge n+2.
\end{equation}
On the other hand, by \eqref{upp-S2k+1} and $(2k+1)(A-k+1)\le (2k+1)A<B$,  we obtain
$$
\begin{aligned}
(2k+1)|S_{2k+1}|
&<(2k+1)(|S_{2k+1}|+1)\\
&\le (2k+1)(A-k+1)B^{2k}\\
&<B^{2k+1}=N_0(k,p)\le n,
\end{aligned}
$$
which contradicts \eqref{S2k+1low}. 
Therefore the procedure terminates after at most $2k$ operations.

Since $|S_j|\le M_j$ whenever $S_j$ is defined and $(M_j)_{j\ge 0}$ is increasing, we obtain 
\begin{equation}\label{eq:order-cutoff}
|S|+1\le M_{2k}+1=B^{2k}<N_0(k,p)\le n.
\end{equation}
In particular, $S\ne V(G)$.
\hfill$\blacksquare$

\medskip

By Claim~\ref{claim:main-operations}, we have $S\subsetneq V(G)$.
Recall that $C_1,\ldots,C_q$ are the connected components of $G[V(G)\setminus S]$ at termination.
Since $V(G)\setminus S\ne\varnothing$, we have $q\ge 1$.
We choose a vertex $x_i\in V(C_i)$ for each $1\le i\le q$.
The set $\{x_1,\ldots,x_q\}$ is an independent set in $G$.
Thus, by \eqref{eq:alpha-bound}, we have $1\le q\le\alpha(G)\le A$.

For each $1\le i\le q$, we start with the set $U_i=\varnothing$.
We consider the vertices $w\in S$ one at a time.
If $|N_G(w)\cap V(C_i)|\ge 2|S|+2$ for some $i$, we choose the smallest such index $i$ and add $w$ to $U_i$ only, leaving $S$ unchanged.
If no such index exists, we add $w$ to none of the sets $U_1,\ldots,U_q$.
Let $D_i=V(C_i)\cup U_i$ for $1\le i\le q$ and let $W=S\setminus\bigcup_{i=1}^q U_i$.
Thus $V(G)=D_1\sqcup\cdots\sqcup D_q\sqcup W$.

The next two claims verify conditions of  Lemma~\ref{lem:quotient} for this decomposition.

\begin{claim}\label{Dhami}
The graph $G[D_i]$ is Hamiltonian-connected for $1\le i\le q$.
\end{claim}

\noindent\textit{Proof of Claim~\ref{Dhami}.}
Fix an index $i$ and distinct vertices $u,v\in D_i$.
Let $m=|U_i\setminus\{u,v\}|+2$.

We first construct $m$ pairwise vertex-disjoint paths $P_1,\ldots,P_m$ in $G[D_i]$ covering $U_i$.
Whenever we choose a neighbor of a vertex $w\in U_i$ in $V(C_i)$, we exclude $u$, $v$ and all previously chosen neighbors.
We verify below that all choices are possible.

If $u\in U_i$, we choose a neighbor $u_1\in V(C_i)$ of $u$ and take the path $P_1=u u_1$.
If $u\in V(C_i)$, we take $P_1=u$.
If $v\in U_i$, we choose a neighbor $v_1\in V(C_i)$ of $v$ and take the path  $P_m=v_1 v$.
If $v\in V(C_i)$, we take $P_m=v$.
For each $w\in U_i\setminus\{u,v\}$, we choose two distinct neighbors $w_1,w_2\in V(C_i)$ in succession and take the path $w_1 w w_2$.
We list these paths in any order as $P_2,\ldots,P_{m-1}$.

The paths $P_1$ and $P_m$ each use one vertex of $C_i$, and each intermediate path uses two.
Since $U_i\subseteq S$, we can bound the total number of vertices required from $C_i$ as follows:
\begin{equation}\label{eq:path-vertices}
2+2|U_i\setminus\{u,v\}|\le 2|S|+2.
\end{equation}
Every vertex of $U_i$ has at least $2|S|+2$ neighbors in $V(C_i)$, so all choices are possible.
Each vertex of $U_i$ lies on exactly one of the paths, and no vertex of $C_i$ is used twice.

For $1\le j\le m-1$, let $a_j$ be the last vertex of $P_j$ and let $b_j$ be the first vertex of $P_{j+1}$.
These $2(m-1)$ vertices are distinct and belong to $V(C_i)$.
We join $a_j$ to $b_j$ by a path $X_j$ for $j=1,\ldots,m-1$, in this order.
Given $X_1,\ldots,X_{j-1}$, we choose $X_j$ in the following induced subgraph of $C_i$:
$$
C_i(j)=C_i\left[V(C_i)\setminus\left(\bigcup_{t=1}^{j-1}V(X_t)\ \cup\ \left(\left(\bigcup_{t=1}^{m}V(P_t)\right)\setminus\{a_j,b_j\}\right)\right)\right].
$$
For $t<j$, the graph $C_i(t)$ excludes both $a_j$ and $b_j$, so neither vertex lies on $X_t$.
Thus $C_i(j)$ contains $a_j$ and $b_j$ but no other vertex of the paths $P_1,\ldots,P_m$ and no vertex of any earlier $X_t$.
We take $X_j$ to be a shortest $a_j$--$b_j$ path for $1\le j\le m-2$ and a Hamiltonian $a_j$--$b_j$ path for $j=m-1$.
If $m=2$, only the latter choice is needed.

We verify that these paths exist.
For $1\le t<j$, the path $X_t$ is a shortest path in $C_i(t)$ and hence has no chord.
Since $C_i(t)$ is an induced subgraph of $G$, alternate vertices of $X_t$ form an independent set in $G$.
By \eqref{eq:alpha-bound}, $X_t$ has at most $2A$ vertices and hence at most $2A-2$ internal vertices.
Its endpoints already lie on the paths $P_1,\ldots,P_m$.
Using \eqref{eq:path-vertices} and $j-1\le m-2\le |S|$, we bound the number of vertices deleted from $C_i$ to form $C_i(j)$:
\begin{equation}\label{eq:avoid-set}
|V(C_i)\setminus V(C_i(j))|\le 2|S|+2+(j-1)(2A-2)\le 2A|S|+2.
\end{equation}
By \eqref{eq:threshold} and \eqref{eq:remaining-components}, we have $2A|S|+2<F(|S|)\le\kappa(C_i)$.
Thus $C_i(j)$ is connected, so we can choose a shortest $a_j$--$b_j$ path in $C_i(j)$ for $1\le j\le m-2$.

Deleting vertices decreases the connectivity by at most the number of vertices deleted.
For $j=m-1$, we therefore obtain the following bound from \eqref{eq:remaining-components} and \eqref{eq:avoid-set}:
\begin{equation}\label{eq:residual-connectivity}
\kappa(C_i(m-1))\ge \kappa(C_i)-(2A|S|+2)\ge F(|S|)-(2A|S|+2)>A.
\end{equation}
Since $\alpha(C_i(m-1))\le\alpha(G)\le A$, Lemma~\ref{lem:chvatal-erdos} implies that $C_i(m-1)$ is Hamiltonian-connected.
Let $X_{m-1}$ be a Hamiltonian path from $a_{m-1}$ to $b_{m-1}$ in $C_i(m-1)$.
By construction, the paths $X_1,\ldots,X_{m-1}$ are pairwise vertex-disjoint and meet the paths $P_1,\ldots,P_m$ only at the prescribed endpoints.
The last path $X_{m-1}$ covers every vertex of $C_i$ not yet used.
Thus $P_1X_1P_2X_2\cdots X_{m-1}P_m$ is a Hamiltonian $u$--$v$ path in $G[D_i]$.
Since $u$ and $v$ were arbitrary, $G[D_i]$ is Hamiltonian-connected.
\hfill$\blacksquare$

\medskip

By the definition of $W$, each $w\in W$ has at most $2|S|+1$ neighbors in $V(C_i)$ for every $i$.
All its other neighbors lie in $S$.
Since $q\le A$, we obtain the following degree bound:
\begin{equation}\label{eq:unassigned-degree}
d_G(w)\le |S|+q(2|S|+1)\le |S|+A(2|S|+1)\qquad\text{for }w\in W.
\end{equation}

\begin{claim}\label{claim:main-parts}
We have
\begin{equation}\label{eq:parts-bound}
q+\alpha(G[W])\le k+1.
\end{equation}
\end{claim}

\noindent\textit{Proof of Claim~\ref{claim:main-parts}.}
Suppose instead that $q+\alpha(G[W])\ge k+2$.
Fix an index $j\in\{1,\ldots,q\}$.
We shall construct an independent set of size $k+1$ without using any vertex of $C_j$.
We choose an independent set $I_W\subseteq W$ of size $\min\{\alpha(G[W]),k+1\}$.
If $|I_W|<k+1$, then $q-1\ge k+1-\alpha(G[W])=k+1-|I_W|$.
We can therefore select $k+1-|I_W|$ distinct indices $i\ne j$, with no indices needed if $|I_W|=k+1$.
For each selected index $i$, at most $(k+1)(2|S|+1)$ vertices of $C_i$ have a neighbor in $I_W$.
By \eqref{eq:threshold} and \eqref{eq:remaining-components}, we have $|V(C_i)|>F(|S|)\ge(k+1)(2|S|+1)$.
We may thus choose a vertex of $C_i$ with no neighbor in $I_W$.
Since no edge of $G$ joins distinct components of $G[V(G)\setminus S]$, the chosen vertices together with $I_W$ form an independent set of size $k+1$ in $G$.

Each vertex chosen from $C_i$ has degree at most $|V(C_i)|-1+|S|$, since all its neighbors lie in $V(C_i)\cup S$.
The selected components have total order at most $n-|V(C_j)|$.
By \eqref{eq:unassigned-degree}, each vertex of $I_W$ has degree at most $|S|+A(2|S|+1)$.
Moreover, $|V(C_j)|>F(|S|)$ and
\begin{equation}\label{fs}
F(|S|)-(k+1)[|S|+A(2|S|+1)]=(k+1)(A+1)>d.
\end{equation} 

 Let $J^*$ denote the set of selected indices.
Therefore $|J^*|=k+1-|I_W|$ and $j\notin J^*$. 
By $\sum_{i\in J^*}|V(C_i)|\le n-|V(C_j)|$ and \eqref{fs}, we obtain
\begin{equation}\label{eq:degree-sum-omission}
\begin{aligned}
\sigma_{k+1}(G)
&\le \bigl[|S|+A(2|S|+1)\bigr]|I_W|
+\sum_{i\in J^*}(|V(C_i)|-1+|S|)\\
&\le (k+1)\bigl[|S|+A(2|S|+1)\bigr]+n-|V(C_j)|\\
&< (k+1)\bigl[|S|+A(2|S|+1)\bigr]+n-F(|S|)\\
&=n-(k+1)(A+1)<n-d.
\end{aligned}
\end{equation}

This contradicts \eqref{eq:sigma-assumption} and proves \eqref{eq:parts-bound}.
\hfill$\blacksquare$

\medskip

By Claims~\ref{Dhami} and~\ref{claim:main-parts}, we apply Lemma~\ref{lem:quotient} to $G$.
Since $G$ has no spanning $k$-ended tree, conclusion (ii) of Lemma~\ref{lem:quotient} yields an admissible $(k+1)$-partition $\mathcal{P}=\{V_1,\ldots,V_{k+1}\}$ of $G$.

Let $Q$ be the quotient graph of $\mathcal{P}$ and let $t$ be the number of vertices of degree at least two in $Q$.
Since $Q$ is connected and $|V(Q)|=k+1\ge 3$, we have $t\ge 1$ and no two vertices of degree one in $Q$ are adjacent.

We choose one vertex $w_i$ from each part $V_i$ as follows.
For each $V_i$ with $d_Q(V_i)\ge 2$, condition (b) of Definition \ref{defadd}  gives $|V_i|\ge 2$ and a unique vertex $u_i\in V_i$ with a neighbor outside $V_i$.
By condition (a), $G[V_i]$ is Hamiltonian-connected, so we may choose $w_i\in N_G(u_i)\cap V_i$.
Since $w_i\ne u_i$, we have $N_G(w_i)\subseteq V_i$ and hence $d_G(w_i)\le |V_i|-1$.

For each $V_i$ with $d_Q(V_i)=1$, let $V_j$ be its unique neighbor in $Q$.
Then $d_Q(V_j)\ge 2$, so every edge joining $V_i$ to $V_j$ is incident with $u_j$.
We choose $w_i\in N_G(u_j)\cap V_i$.
Thus $N_G(w_i)\setminus V_i=\{u_j\}$ and hence $d_G(w_i)\le |V_i|$.

For each $i$, every neighbor of $w_i$ outside $V_i$ is one of the vertices $u_j$, none of which belongs to $\{w_1,\ldots,w_{k+1}\}$.
It follows that $\{w_1,\ldots,w_{k+1}\}$ is an independent set in $G$.
We apply \eqref{eq:sigma-assumption} to this set and sum the degree bounds over all $k+1$ parts:
\begin{equation}\label{eq:quotient-degree-sum}
n-d\le \sigma_{k+1}(G)\le \sum_{i=1}^{k+1}d_G(w_i)\le \sum_{i=1}^{k+1}|V_i|-t=n-t.
\end{equation}
Consequently, $1\le t\le d$.
Since $d=0$ for $k\le p-2$, we must have $k\ge p-1$.

We now show that $t\ge d+1$.
If $t=1$, then $Q$ is a star.
Without loss of generality, we assume that the center is $V_1$.
By construction, $w_1,\ldots,w_{k+1}$ are pairwise nonadjacent neighbors of $u_1$.
Since $k+1\ge p$, the vertex $u_1$ together with any $p$ of these vertices induces a $K_{1,p}$ in $G$, a contradiction.

Thus $t\ge 2$.
Fix a part $V_i$ with $d_Q(V_i)\ge 2$.
Since $Q$ is connected, $V_i$ has a neighbor $V_j$ with $d_Q(V_j)\ge 2$.
By condition (b) of Definition \ref{defadd} applied to both $V_i$ and $V_j$, we have $u_iu_j\in E(G)$.
Let $r_i$ denote the number of vertices of degree one in $Q$ that are adjacent to $V_i$.
For each such neighbor $V_\ell$, recall that $w_\ell\in N_G(u_i)\cap V_\ell$.
Thus $u_i$ is adjacent to $w_i$, $u_j$ and all these $r_i$ vertices $w_\ell$.
Clearly, $w_i$, $u_j$ and other $r_i$ vertices $w_\ell$ are independent in $G$.
Since $G$ is $K_{1,p}$-free, 
we have $r_i\le p-3$.

Every vertex of degree one in $Q$ is adjacent to exactly one vertex of degree at least two.
We can therefore bound the order of $Q$ in terms of $t$:
\begin{equation}\label{eq:quotient-part-count}
k+1=t+\sum_{i:\,d_Q(V_i)\ge 2}r_i\le t+(p-3)t=(p-2)t.
\end{equation}
Since $k\ge p-1$, it follows from \eqref{eq:quotient-part-count} and the definition of $d$ that

\begin{equation}\label{eq:t-bound}
t\ge \left\lceil\frac{k+1}{p-2}\right\rceil=\left\lfloor\frac{k}{p-2}\right\rfloor+1=d+1.
\end{equation}
This contradicts $t\le d$ from \eqref{eq:quotient-degree-sum}.
Hence $G$ has a spanning $k$-ended tree.
\end{proof}

\section*{Acknowledgments}
This work is supported by National Natural Science Foundation of China (No.\ 12271251), 
the Fundamental Research Funds for the Central Universities (No.\ NJ2026048), 
and the Postgraduate Research \& Practice Innovation Program of Jiangsu Province (No.\ 26CXJH0986). 

\section*{Declarations}
During the preparation of this work, the authors used AI systems to assist in exploring potential approaches to the proof of the main theorem. All AI-generated suggestions were verified and refined by the authors.

\end{document}